\pdfoutput=1
\documentclass[reqno]{amsart}

\usepackage[T1]{fontenc}
\usepackage[utf8]{inputenc}
\usepackage{amsmath,amssymb,amsthm}
\usepackage{mathrsfs}
\usepackage{booktabs}
\usepackage{enumitem}
\usepackage{calc}

\usepackage[foot]{amsaddr}

\usepackage[margin=1.1in]{geometry}

\usepackage[authoryear,round]{natbib}

\usepackage[colorlinks=true, pdfstartview=FitV, linkcolor=blue,
            citecolor=blue, urlcolor=blue]{hyperref}
\usepackage[usenames]{color}

\makeatletter
\newcommand{\namedlabel}[2]{%
  \begingroup
  \def\@currentlabel{#2}%
  \phantomsection\label{#1}%
  #2%
  \endgroup
}
\makeatother

\theoremstyle{plain}
\newtheorem{theorem}{Theorem}
\newtheorem{lemma}[theorem]{Lemma}
\newtheorem{proposition}[theorem]{Proposition}
\newtheorem{corollary}[theorem]{Corollary}

\theoremstyle{definition}
\newtheorem{definition}[theorem]{Definition}
\newtheorem{example}[theorem]{Example}
\newtheorem{remark}[theorem]{Remark}

\newcommand{\R}{\mathbb{R}}
\newcommand{\E}{\mathbb{E}}
\newcommand{\Var}{\operatorname{Var}}
\newcommand{\Cov}{\operatorname{Cov}}

\newcommand{\sgn}{\operatorname{sgn}}

\newcommand{\W}{\mathsf{W}}
\newcommand{\CVaR}{\operatorname{CVaR}}

\newcommand{\1}{\mathbf{1}}

\def\cF{\mathcal{F}}

\def\cX{\mathcal{X}}

\def\bP{\mathbb{P}}
\def\bE{\mathbb{E}}
\def\bR{\mathbb{R}}

\def\bN{\mathbb{N}}

\usepackage{xcolor}

\title[Rigidity of conditional dispersion]{Rigidity of conditional dispersion for Gaussian vectors and uniqueness of the 20/60/20 rule}
\author{Aleksandra Bieniek$^{\ast}$, Damian Jelito$^{\ast}$, Marcin Pitera$^{\ast}$}
\address{$^{\ast}$ Jagiellonian University, Institute of Mathematics, Krak\'o{w}, Poland}

\email{a.bieniek@student.uj.edu.pl}
\email{damian.jelito@uj.edu.pl}
\email{marcin.pitera@uj.edu.pl}

\begin{document}

\begin{abstract}
We study conditional dispersion balance for multivariate Gaussian vectors. The conditioning events are interval-based and determined by a fixed linear combination of the margins; balance means that the conditional dispersions agree for every linear projection of the initial vector. For two broad classes of dispersion measures, we show that the considered balance forces equality of the conditional covariance matrices. In fact, for mixture-independent dispersion measures, we establish an even stronger identification which shows that balance between distinct intervals that are not reflections of one another forces the dispersion measure to be a strictly increasing function of variance on its entire domain. Examples distinguish covariance rigidity from identification of the dispersion functional. As a consequence, under either class, the split close to 20/60/20 is the only full three-set quantile split on which population dispersion balance can be achieved, which further motivates the use of this ratio in score-based population stratification and its statistical applications.


\end{abstract}

\maketitle


\section{Introduction}\label{sec:intro}
Splitting a population into groups according to a single score is a routine step in statistics and risk management: assets are sorted into top, middle and bottom performers, market regimes are separated into calm and stressed periods, and heterogeneous samples are stratified before group-specific models are fitted \citep[see, e.g.,][]{FraRaf2002,ZeiHotHor2008,Hen2015,PaczekEtAl2026}. Such a selection changes the dispersion within the groups even when the underlying population is homogeneous. For a Gaussian vector, conditioning on a range of a linear score alters the variances and correlations of every variable correlated with the score \citep{Tal1961,Tal1965}; in finance, this mechanism produces spurious changes in correlation between calm and turbulent periods \citep{BoyGibLor1997,LonSol2001,ForRig2002}. It is therefore natural to ask for which groups the selection effect cancels out, that is, when groups located at different levels of the score exhibit the same dispersion.

When dispersion is measured by variance, the answer is remarkably rigid. \citet{JaworskiPitera2016} showed that if a Gaussian population is split into three groups by a linear score, the conditional covariance matrices of the groups coincide for exactly one split, with probabilities of approximately $19.81\%$, $60.38\%$ and $19.81\%$, irrespective of the mean, the covariance matrix and the score. This phenomenon, which we refer to as {\it the 20/60/20 rule}, has since been used in normality testing, in the characterization of distributions, and in risk and portfolio management \citep{JelitoPitera2021,JaworskiPitera2020, PaczekEtAl2026}. Variance, however, is only one of many ways to quantify spread. Mean absolute deviation, Gini mean difference, and downside or tail-based deviations are standard alternatives \citep{KonYam1991,ShaYit1984,Yitzhaki2003,RockafellarUryasevZabarankin2006,Furman2017}, and different measures may order the same distributions differently \citep{BickelLehmann1976,Gagolewski2015}. Moreover, conditioning on an interval destroys Gaussianity, that is, the conditional laws in different groups are not rescaled copies of one another and differ in skewness and tail shape. A priori, another dispersion measure could therefore balance a different collection of groups, and the 20/60/20 rule could be an artifact of choosing variance. We show that this is not the case for two broad classes of dispersion measures.

To make this statement more precise, we fix a Gaussian vector $X$ of dimension $d\ge2$, a linear score $Y=a^\top X$ and two intervals $A_1,A_2$. We say that the groups $\{Y\in A_1\}$ and $\{Y\in A_2\}$ are \emph{balanced} for a dispersion measure $D$ if every linear combination $\lambda^\top X$, for arbitrary $\lambda\in \bR^d$, has the same conditional dispersion in both groups. This requirement does not depend on the choice of coordinates and reflects practice, where portfolio returns, weighted scores and regression residuals are all linear combinations of the underlying variables \citep{LiChe1985,CroRui2005}. Note that while for variance balance is equivalent to the equality of conditional covariance matrices \citep{JawPit2017}, for other measures the map $\lambda\mapsto D(\lambda^\top X\mid Y\in A_i)$ need not be a quadratic form, so no such reduction is available in advance. We consider two broad classes of dispersion measures, neither of which contains the other. The first consists of the law-invariant generalized deviation measures of \citet{RockafellarUryasevZabarankin2006} that are continuous in mean square \citep[see also][]{Grechuk2010}; it includes standard deviation, mean absolute deviation, Gini deviation, semideviations and conditional value-at-risk (CVaR) deviation. The second consists of \emph{mixture-independent} measures, which rank centered distributions in agreement with the von Neumann--Morgenstern independence axiom \citep[see][and references therein]{HersteinMilnor1953,Chew1989,Dekel1986}; it includes variance and all central absolute moments.

Our results show that, for Gaussian vectors and the two classes considered, every balanced pair of intervals is already balanced for variance. First, we establish \emph{covariance rigidity} (Theorems~\ref{thm:general-deviation} and~\ref{thm:variance-characterization}): for every measure in either class, balance forces the conditional covariance matrices to coincide. A different dispersion measure can thus destroy balance, but it can never create it. Second, for mixture-independent measures we obtain a much stronger \emph{identification} result (Theorem~\ref{thm:variance-characterization2}): if two distinct intervals that are not mirror images of each other are balanced, then $D$ is a strictly increasing function of variance on its entire domain. A single balanced pair of Gaussian groups therefore determines how the measure ranks all distributions with finite moments. Third, we conclude that the 20/60/20 proportions are \emph{universal} (Corollary~\ref{co:population-balance}): under either class, a balanced split of the population into three quantile groups can only have these proportions.

The presented results lead to a sharp dichotomy. Under mixture independence, a balanced three-group split exists only for increasing functions of variance. For instance, for mean absolute deviation, or any central absolute moment of order $p\neq2$, the median split is balanced, but no split into three quantile groups is. For generalized deviation measures, the proportions are equally fixed, but existence depends on the measure: for CVaR deviation at small levels no balanced three-group split exists (Example~\ref{ex:cvar}), while Example~\ref{ex:max-deviation} exhibits a measure not determined by variance for which the 20/60/20 split is balanced. The examples in Section~\ref{sec:examples} illustrate the role of the assumptions. In dimension one, balance does not imply covariance equality (Example~\ref{ex:cumulant}), and neither does moment continuity without mixture independence (Example~\ref{ex:outside}). Identification fails for generalized deviation measures (Example~\ref{ex:max-deviation}) and for non-interval conditioning sets (Example~\ref{ex:borel-balance}).

Overall, for Gaussian vectors, the 20/60/20 proportions do not depend on the choice of the dispersion measure within the two classes considered, although the existence of a balanced split does. This complements \citet{JaworskiPitera2020}, where the dispersion measure is fixed and the distribution is identified; here the distribution is fixed and, for mixture-independent measures, the dispersion measure is identified. All results are exact population statements; the sampling stability of the resulting groups is a separate question \citep{Hen2007}.

The paper is organized as follows. Section~\ref{sec:Gaussian} recalls Gaussian regression and conditional covariances, and Section~\ref{S:conditional.balance} introduces dispersion measures and conditional balance. Section~\ref{sec:dispersion} contains the main results, Section~\ref{S:population.partitioning} derives the universality of the 20/60/20 rule, and Section~\ref{sec:examples} collects the counterexamples. Technical lemmas are gathered in Appendix~\ref{sec:appendix}.


\section{Preliminaries}\label{sec:Gaussian}

Let $(\Omega,\mathcal F,\mathbb P)$ be a standard atomless probability space. We consider a multivariate normal vector $X\sim N_d(\mu,\Sigma)$, where $d\ge2$ is the dimension, $\mu\in\R^{d}$ is the mean vector and $\Sigma$ is a positive definite variance-covariance matrix. Given an event $B\in\cF$ such that $\bP[B]>0$, we define the conditional mean vector and conditional variance-covariance matrix of $X$ on $B$ by
\begin{align*}
\mathbb{E}[X\mid B] & :=\bP[B]^{-1}\bE[1_{B} X],\\
\operatorname{Cov}(X\mid B) & :=\mathbb{E}\left[(X-\mathbb{E}[X\mid B])(X-\mathbb{E}[X\mid B])^\top\mid B\right];
\end{align*}
we also use $\Var(U\mid B) :=\bE[(U-\bE[U\mid B])^2\mid B]$ for a generic random variable $U\in L^2(\Omega,\cF,\bP)$. Next, we fix $a\in\R^d\setminus\{0\}$ and consider a benchmark random variable
\begin{equation}\label{eq:Y}
Y:=a^\top X,
\end{equation}
with mean $\mu_Y:=a^\top\mu$, variance $\sigma_Y^2:=a^\top\Sigma a$, and distribution function $F_Y$. We are interested in conditional characteristics of $X$ on the interval-based events generated by the benchmark. Namely, we use $S:=\{(\ell,r)\colon \ell,r\in \bR\cup \{\pm\infty\},\textrm{ and }\,\ell<r \}$ to denote the set of all open intervals on $\bR$, and consider conditioning events of the form
\[
B=\{Y\in A\},
\]
where $A\in S$; note that for any $A\in S$ we get $\bP[Y \in A]>0$. Furthermore, from \cite{JaworskiPitera2016}, we know that the conditional mean and conditional covariance matrix of $X$ on $\{Y\in A\}$ can be expressed in terms of the unconditional parameters of $X$ and conditional characteristics of $Y$.

\begin{proposition}[Conditional mean and conditional covariance matrix]\label{prop:conditional-covariance}
Let $X\sim N_d(\mu,\Sigma)$, $a\in \bR^d\setminus \{0\}$, $Y=a^\top X$, and $A\in S$. Then, we have
\begin{align}
\mathbb{E}[X\mid Y\in A] &=\mu +\left(\mathbb{E}[Y\mid Y\in A]-\mu_Y\right)\tfrac{\Sigma a}{\sigma^2_Y},\label{eq:conditional-mean}\\
\Cov(X\mid Y\in A) & =\Sigma+\left(\Var(Y\mid Y\in A)-\sigma^2_Y\right)\tfrac{\Sigma aa^\top\Sigma}{\sigma_Y^4}.\label{eq:conditional-covariance}
\end{align}
\end{proposition}

\begin{proof}
We follow the Gaussian regression argument of \citet[Lemma~3.2]{JaworskiPitera2016}. Set $\beta:=\Sigma a/\sigma_Y^2$ and $W:=(W_1,\ldots,W_d)=X-\mu-\beta(Y-\mu_Y)$. By direct calculations, we get $\bE[W]=0$, $\Cov(W)=\Sigma-\sigma_Y^2\beta\beta^\top$, and $\Cov(W_i,Y)=0$, for $i\in \{1,\ldots, d\}$. As $(W,Y)$ is jointly Gaussian, we get that $W$ and $Y$ are independent. Consequently,
\begin{align*}
\bE[X\mid Y\in A] &=\bE[\mu+\beta(Y-\mu_Y)+W\mid Y\in A]=\mu +(\bE[Y\mid Y\in A]-\mu_Y)\beta,
\end{align*}
which shows \eqref{eq:conditional-mean}. Similarly, using independence-additivity of conditional covariance, we get
\[
\Cov(X\mid Y\in A)=\Var(Y\mid Y\in A)\beta\beta^\top+\Cov(W),
\]
from which \eqref{eq:conditional-covariance} follows.
\end{proof}
From Proposition~\ref{prop:conditional-covariance} we see that the equality of conditional covariance matrices of $X$ on two different conditioning events is equivalent to the equality of conditional variances of $Y$, that is, for $A_1,A_2\in S$, we have
\begin{equation}\label{eq:iff.first}
\Cov(X\mid Y\in A_1)=\Cov(X\mid Y\in A_2) \quad\iff\quad \Var(Y\mid Y\in A_1)=\Var(Y\mid Y\in A_2).
\end{equation}
Thus, since $\Var(\lambda^\top X\mid Y\in A) =\lambda^\top\Cov(X\mid Y\in A)\lambda$, for $\lambda\in\bR^d$ and $A\in S$, these equivalent conditions hold if and only if
\begin{equation}\label{eq:balance.pre}
\Var(\lambda^\top X\mid Y\in A_1) = \Var(\lambda^\top X\mid Y\in A_2), \qquad \lambda\in\bR^d.
\end{equation}
Condition \eqref{eq:balance.pre} states that, for every linear projection of $X$, the projection's conditional variances on $\{Y\in A_1\}$ and $\{Y\in A_2\}$ are equal. The rigidity question central to this paper is whether an analogous balance for another dispersion measure holds and whether it implies variance balance.

\section{Dispersion measures and conditional balance}\label{S:conditional.balance}
Let us now formally define a dispersion measure on a more general space of random variables and introduce the concept of conditional balance. In this paper, we focus on two linear spaces of random variables $\cX$, and assume either $\mathcal X=L^2(\Omega,\mathcal F,\mathbb P)$ or $\mathcal X=\bigcap_{p=1}^\infty L^p(\Omega,\mathcal F,\mathbb P)$, both of which contain Gaussian random variables. Furthermore, for generic random variables $U,W\in L^2(\Omega, \mathcal{F},\mathbb{P})$ we write $U\sim W$ or $U\stackrel{d}{=}W$ if the laws of $U$ and $W$ coincide, and use notation
\[
\|U\|_2:=\sqrt{\E U^2} \quad\textrm{and}\quad  \W_2(U,W):=\inf_{\substack{U'\sim U, W'\sim W}} \|W'-U'\|_2,
\]
to denote the $L^2$-norm and the 2-Wasserstein distance, respectively. For convenience, we also write $\cX_0:=\{U\in\cX:\E[U]=0\}$ for the subfamily of centered random variables.

\begin{definition}[Dispersion measure]\label{d:dispersion.measure}
We call a functional $D\colon \cX\to [0,\infty)$ a {\it dispersion measure} if it satisfies
\begin{itemize}[leftmargin=*, labelindent=0pt, align=left, labelwidth=\widthof{-}, labelsep=0.5em]
\item[-] \emph{Law invariance:} $D(U)=D(V)$ whenever $U\stackrel{d}{=}V$ and $U,V\in \cX$.
\item[-] \emph{Translation invariance:} $D(U+c)=D(U)$ for all $U\in\cX$ and $c\in\R$.
\item[-] \emph{Non-degeneracy:} $D(U)=0$ if and only if $U$ is almost surely constant.
\end{itemize}
\end{definition}
The properties listed in Definition~\ref{d:dispersion.measure} ensure that dispersion depends only on the distribution, is unaffected by shifts in location, and vanishes precisely for constant random variables. For related axiomatic treatments, see \citet{Furman2017,Grechuk2010}. Next, we define the notion of conditioning and balance. The conditional dispersion is defined following a logic similar to the one presented in Section~\ref{sec:Gaussian}, see~\eqref{eq:balance.pre}.

\begin{definition}[Conditional dispersion]\label{def:conditioning}
Let $D$ be a dispersion measure and let $B\in \cF$ be such that $\bP[B]>0$. The conditional dispersion functional $D(\cdot\mid B):\cX\to [0,\infty)$ is defined by
\[
D(U\mid B):=D(U_B),\quad U\in \cX,
\]
where $U_B\in\cX$ is a random variable having a distribution equal to the conditional distribution of $U$ on $B$, i.e., $\mathbb{P}[U_B\in C]=\mathbb{P}[U\in C|B]$ for any $C\in \mathcal{B}(\R)$.
\end{definition}

Definition~\ref{def:conditioning} is well posed due to the law-invariance of $D$ and the fact that the atomless space permits the existence of $U_B$; also, note that $U_B\in\cX$ as for a fixed $p\ge1$ such that $\E|U|^p<\infty$, we have $\E|U_B|^p =\tfrac{\E[|U|^p\mathbf1_B]}{\mathbb P[B]} \le\tfrac{\E|U|^p}{\mathbb P[B]}<\infty$. In general, $D(U\mid B)\ne D(U\mathbf1_B)$ as $U_B\stackrel{d}{=} U\mathbf1_B$ need not hold. For completeness, note that for $D\equiv \Var$ we recover the conditional variance defined in Section~\ref{sec:Gaussian}, that is, we have $D(U\mid B)=\Var(U\mid B)$.

\begin{definition}[Balanced events]\label{def:balance}
Let $D$ be a dispersion measure, and let $B_1,B_2\in \cF$ be such that $\bP[B_1]>0$ and $\bP[B_2]>0$. For a given $d$-dimensional random vector $X$ with margins in $\cX$, we say that the events $B_1$ and $B_2$ are \emph{$D$-balanced} if
\begin{equation}\label{eq:D-balance}
D(\lambda^\top X\mid B_1)=D(\lambda^\top X\mid B_2),\qquad \textrm{for all }\lambda\in\R^d.
\end{equation}
\end{definition}

With a slight abuse of notation, for the normal random vector $X$ and benchmark $Y$ defined in Section~\ref{sec:Gaussian}, we say that $A_1,A_2\in S$ are {\it $D$-balanced} if the events $B_1=\{Y\in A_1\}$ and $B_2=\{Y\in A_2\}$ are $D$-balanced for $X$.  We note that the benchmark's input weights and conditioning sets remain fixed, that is, one should distinguish between the fixed parameter $a\in \bR^d\setminus\{0\}$ and free parameter $\lambda\in \bR^d$. Next, we show that, for $d\ge2$, the $D$-balance of $A_1$ and $A_2$ is equivalent to a condition expressed only in terms of the conditional laws of $Y$ on $\{Y\in A_1\}$ and $\{Y\in A_2\}$; this reduction is used in the proofs of the main results.
 
\begin{proposition}[Reduction to the conditional laws of the benchmark]\label{prop:reduction}
Let $X\sim N_d(\mu,\Sigma)$, $d\ge2$, and $Y=a^\top X$. Assume $D$ is a dispersion measure and $A_1,A_2\in S$. Then, the intervals $A_1$ and $A_2$ are $D$-balanced if and only if
\begin{equation}\label{eq:eps-balance}
D(tU_1+sN)=D(tU_2+sN),\qquad t\in\bR,\ s\ge0,
\end{equation}
where $U_i$ has the conditional law of $Y-\E[Y\mid Y\in A_i]$ given $\{Y\in A_i\}$\footnote{In other words, $U_i$ has distribution function $F_{U_i}(z)=\bP[Y-\E[Y\mid Y\in A_i]\le z\mid Y\in A_i]$, for $z\in\bR$.}, $i\in\{1,2\}$, and $N\sim N(0,1)$ is independent of $(U_1,U_2)$. 
\end{proposition}
\begin{proof}
Assume that $A_1$ and $A_2$ are $D$-balanced.
Set $\beta:=\Sigma a/\sigma_Y^2$ and $W:=(W_1,\ldots,W_d)=X-\mu-\beta(Y-\mu_Y)$ as in Proposition~\ref{prop:conditional-covariance}. Since $d\ge2$ and $\Sigma$ is positive definite, we know there is a vector $b\in\bR^d$ such that $b^\top\Sigma a=0$ and $b^\top\Sigma b=1$; this follows from the Gram--Schmidt orthonormalization, with respect to the inner product $(x,y)\mapsto x^\top\Sigma y$, of any basis of $\bR^d$ whose first element is $a$. Fix $t\in\bR$, $s\ge0$, and set
\[
\lambda:=ta+sb.
\]
Using $b^\top\Sigma a=0$ and $b^\top\Sigma b=1$, we get $\lambda^\top\beta=\tfrac{ta^\top\Sigma a+sb^\top\Sigma a}{\sigma_Y^2}=t$ and
\begin{equation}\label{eq:s2}
\lambda^\top(\Sigma-\sigma_Y^2\beta\beta^\top)\lambda=\lambda^\top\Sigma\lambda-\sigma_Y^2t^2=t^2a^\top\Sigma a+2ts\,a^\top\Sigma b+s^2b^\top\Sigma b-\sigma_Y^2t^2=s^2.
\end{equation}
Thus, noting that $D$ is translation invariant, for $i\in\{1,2\}$, we get
\begin{align*}
D(\lambda^\top X\mid Y\in A_i)&=D(\lambda^\top\mu+\lambda^\top\beta(Y-\mu_Y)+\lambda^\top W\mid Y\in A_i)\\
&=D(t(Y-\E[Y\mid Y\in A_i])+\lambda^\top W\mid Y\in A_i).
\end{align*}
Noting that, by \eqref{eq:s2}, the random variable $\lambda^\top W\sim N(0,s^2)$ is independent of $Y$, and recalling the law invariance of $D$, we get
\begin{equation}\label{eq:TUisN}
D(\lambda^\top X\mid Y\in A_i)=D(tU_i+sN),\qquad i\in\{1,2\}.
\end{equation}
Thus, combining \eqref{eq:TUisN} and \eqref{eq:D-balance}, and noting that the choice of $(t,s)$ was arbitrary, we get \eqref{eq:eps-balance}. Conversely, assume that \eqref{eq:eps-balance} holds and fix $\lambda\in\bR^d$. Setting $t:=\lambda^\top\beta$ and $s:=(\lambda^\top(\Sigma-\sigma_Y^2\beta\beta^\top)\lambda)^{1/2}$, we get $\lambda^\top W\sim N(0,s^2)$, so that, using the same reasoning as above, we get \eqref{eq:TUisN}. Combining \eqref{eq:TUisN} and \eqref{eq:eps-balance}, and noting that the choice of $\lambda$ was arbitrary, we get \eqref{eq:D-balance}, which concludes the proof.
\end{proof}

One can show that for a general dispersion measure $D$, distinct $D$-balanced intervals need not exist; see, e.g.,  Example~\ref{ex:borel-balance}. The next example shows that balance can be achieved for variance.

\begin{example}[$D$-balance for variance dispersion]\label{ex:variance.D}
Fix $D\equiv \Var$. Recalling that \eqref{eq:balance.pre} is equivalent to \eqref{eq:iff.first} we get that $D$-balance condition is equivalent to
\begin{equation}\label{eq:balance.example1}
\Cov(X\mid Y\in A_1)=\Cov(X\mid Y\in A_2),
\end{equation}
which in turn is induced by the equality $\Var(Y\mid Y\in A_1)=\Var(Y\mid Y\in A_2)$. This equality is true e.g. for $A_1=(-\infty,F^{-1}_Y(0.5))$ and $A_2=(F^{-1}_Y(0.5),\infty)$, so that the 50/50 benchmark-based population split is $D$-balanced for multivariate normal $X$. One can also show that there exists $q_*\approx 0.198$ for which we have pairwise equality \eqref{eq:D-balance} for three sets $A_1=(-\infty,F^{-1}_Y(q_*))$, $A_2=(F^{-1}_Y(q_*),F^{-1}_Y(1-q_*))$, and $A_3=(F^{-1}_Y(1-q_*),\infty)$. This is linked to the {\it 20/60/20 rule} that is further discussed in Section~\ref{S:population.partitioning}.
\end{example}
Finally, we note that $\lambda\mapsto D(\lambda^\top X\mid B_i)$ need not be a quadratic form, so the matrix reformulation similar to the one in \eqref{eq:balance.example1} is not automatic.

\section{Covariance rigidity and variance characterization}\label{sec:dispersion}
In this section, we study a link between the balance condition for a dispersion measure $D$ and the variance balance for Gaussian vectors. The first key result of this section shows that, for two broad classes of dispersion measures, $D$-balance implies $\Var$-balance. The second key result shows that for mixture-independent dispersions, the existence of $D$-balance imposes a specific structure on $D$, such that the dispersion ordering is the same as for variance.

\subsection{Generalized deviation measures}\label{sec:Aaxioms}
Following \citet{RockafellarUryasevZabarankin2006}, we fix $\cX=L^{2}(\Omega,\cF,\bP)$ and consider dispersion measures satisfying positive homogeneity, subadditivity, and $L^2$ continuity. Namely, we impose the following additional assumptions on $D\colon \cX\to [0,\infty)$:

\begin{itemize}[leftmargin=*, labelindent=0pt, align=left, labelwidth=\widthof{\textbf{(A.1)}}, labelsep=0.5em]
\item[\textbf{(\namedlabel{A.1}{A.1})}] \emph{Positive homogeneity:} $D(rU)=rD(U)$ for $r>0$ and $U\in\cX$.
\item[\textbf{(\namedlabel{A.2}{A.2})}] \emph{Subadditivity:} $D(U+V)\le D(U)+D(V)$ for $U,V\in \cX$.
\item[\textbf{(\namedlabel{A.3}{A.3})}] \emph{$L^2$-continuity:} $\|U_n-U\|_2\to0$ implies $D(U_n)\to D(U)$.
\end{itemize}

A dispersion measure satisfying \eqref{A.1}--\eqref{A.2} is called a \emph{generalized deviation measure} and it belongs to the law-invariant subclass of the deviation measures analyzed in \citet{RockafellarUryasevZabarankin2006}. Conditions \eqref{A.1}--\eqref{A.2} make $D$ sublinear and hence convex. The condition \eqref{A.3} is a structural assumption that is equivalent to lower semicontinuity; it allows robust representation of the deviation measure, see \citet[Proposition~2]{RockafellarUryasevZabarankin2006}.

\begin{example}[Generalized deviation measures]\label{ex:practical}
Examples of generalized deviation measures satisfying \eqref{A.3} include standard deviation $D_1(U)=\sqrt{\Var(U)}$, mean absolute deviation $D_2(U)=\E|U-\E U|$, Gini deviation $D_3(U)=\frac12\E|U-U'|$, lower semideviation $D_4(U)=\sqrt{\E(U-\E U)_-^2}$, and conditional value-at-risk deviation $D_5(U)=\CVaR_\alpha(U-\E U)$, $\alpha\in(0,1)$; in the definitions, $U'$ is an independent copy of $U$, and $\CVaR_\alpha(V)=-\alpha^{-1}\int_0^\alpha F_V^{-1}(u)\,du$. See \citet{RockafellarUryasevZabarankin2006}, \citet{Yitzhaki2003}, and \citet{Nisani2023}. Note that variance is a dispersion measure but not a generalized deviation measure: it is positively homogeneous of degree two rather than one; still, standard deviation belongs to the class and induces the same ordering as variance.
\end{example}
 
We now state the first main result, which shows that balance under a generalized deviation measure implies variance balance.
\begin{theorem}\label{thm:general-deviation}
Let $X\sim N_d(\mu,\Sigma)$, $d\geq2$, and $Y=a^\top X$. Assume $D$ is a dispersion measure satisfying \emph{\eqref{A.1}--\eqref{A.3}} and the intervals $A_1,A_2\in S$ are $D$-balanced, that is, we have 
\begin{equation}\label{eq:th1.1}
D(\lambda^\top X\mid Y\in A_1)=D(\lambda^\top X\mid Y\in A_2),\qquad \textrm{for all }\lambda\in\R^d.
\end{equation}
Then, $A_1$ and $A_2$ are $\Var$-balanced, and we have $\Cov(X\mid Y\in A_1)=\Cov(X\mid Y\in A_2)$.
\end{theorem}

\begin{proof}
Assume that $A_1,A_2\in S$ are such that \eqref{eq:th1.1} holds and $A_1\neq A_2$; otherwise there is nothing to prove. Let $(U_1,U_2,N)$ be as in Proposition~\ref{prop:reduction}, so that we have
\begin{equation}\label{eq:eps-balance22}
D(tU_1+sN)=D(tU_2+sN),\qquad t\in\bR,\ s\ge0.
\end{equation}
Let us now consider $s=1$ and $t=\varepsilon$, for $\varepsilon\to 0$. We first show that
\begin{equation}\label{eq:W_2}
  \W_2\Big(\varepsilon U_i+N,\ \sqrt{1+\varepsilon^2 \Var(U_i)}\,N\Big)=O(\varepsilon^3),
  \qquad \varepsilon\downarrow 0 .
\end{equation}
Let $Z_i\sim N(0,\Var(U_i))$ be independent of $N$. Then
$\varepsilon Z_i+N\overset{d}{=}\sqrt{1+\varepsilon^2 \Var(U_i)}\,N$, and as $\W_2(cV,cV')=c\,\W_2(V,V')$ for $c>0$, we get
\begin{equation}\label{eq:W2_helper}
      \W_2\Big(\varepsilon U_i+N,\ \sqrt{1+\varepsilon^2 \Var(U_i)}\,N\Big)
  =\W_2\big(\varepsilon U_i+N,\ \varepsilon Z_i+N\big)
  =\varepsilon\, \W_2\big(U_i+\frac{1}{\varepsilon}\,N,\ Z_i+\frac{1}{\varepsilon}\,N\big).
\end{equation}
Noting that $\E e^{\eta U_i^2}<\infty$ for sufficiently small $\eta>0$ (as $U_i$ is truncated Gaussian) and using \cite[Corollary~2.2]{CheNil2022}, we get
$
\W_2\big(U_i+\frac{1}{\varepsilon}\,N,\ Z_i+\frac{1}{\varepsilon}\,N\big) = O(\varepsilon^2);
$
note that the Gaussian term in \cite[Corollary~2.2]{CheNil2022} vanishes as $U_i$ and $Z_i$ have the same mean and variance.
Multiplying this by $\varepsilon$ and using~\eqref{eq:W2_helper}, we get~\eqref{eq:W_2}. Consequently, using Lemma~\ref{lm:wasserstein}, which requires \eqref{A.1}--\eqref{A.3}, and \eqref{eq:W_2}, we obtain
\begin{equation}\label{eq:wass.3}
|D(N+\varepsilon U_i)-D\bigl(\sqrt{1+\varepsilon^2\Var(U_i)}\,N\bigr)|\leq K \, \W_2\left(\varepsilon U_i+N,\, \sqrt{1+\varepsilon^2\Var(U_i)}\,N\right)= O(\varepsilon^3).
\end{equation}
From \eqref{A.1}, we know that $D\bigl(\sqrt{1+\varepsilon^2\Var(U_i)}\,N\bigr)=\sqrt{1+\varepsilon^2\Var(U_i)}\,D(N)$, so using~\eqref{eq:wass.3} and applying the Taylor expansion of $x\mapsto\sqrt{1+x}$ at $0$, that is $\sqrt{1+\varepsilon^2\Var(U_i)}=1+\tfrac12\Var(U_i)\,\varepsilon^2+O(\varepsilon^4)$, we get
\begin{equation}\label{eq:expans}
D(N+\varepsilon U_i)=D(N)+\tfrac12D(N)\Var(U_i)\,\varepsilon^2+O(\varepsilon^3),
\qquad\varepsilon\downarrow0.
\end{equation}
Combining this with \eqref{eq:eps-balance22}, we get
 \[
D(N)+\tfrac12D(N)\Var(U_1)\,\varepsilon^2+O(\varepsilon^3)=D(N)+\tfrac12D(N)\Var(U_2)\,\varepsilon^2+O(\varepsilon^3),
 \]
which leads to $\tfrac12D(N)\big(\Var(U_1)-\Var(U_2)\big)=\tfrac{O(\varepsilon^3)}{\varepsilon^2}$. By taking the limit $\varepsilon \to 0$ and noting that $D(N)>0$, we get $\Var(U_1)=\Var(U_2)$. Recalling the definition of $U_i$, this implies
\[
\Var(Y\mid Y\in A_1)=\Var(Y\mid Y\in A_2)
\]
and concludes the proof due to Proposition~\ref{prop:conditional-covariance}.
\end{proof}

Theorem~\ref{thm:general-deviation} can be applied to several conditioning events by considering pairwise equalities. Also,  the reverse implication in Theorem~\ref{thm:general-deviation} need not hold, that is, there are intervals that are $\Var$-balanced but not $D$-balanced for a prescribed generalized deviation measure $D$.

\begin{example}[$\Var$-balanced but not $D$-balanced]\label{ex:cvar}
Let $X=(X_1,X_2)$ be a Gaussian vector with standardized margins that are independent of each other. Take $a=(1,0)$, so that $Y=X_1$. Choose $z>0$ such that $\Var(Y\mid Y<-z)=\Var(Y\mid |Y|<z)$; the existence of such $z$ follows from \citet[Lemma~3.3]{JaworskiPitera2016}. Then, from Proposition~\ref{prop:conditional-covariance}, we get that $A_1:=(-\infty,-z)$ and $A_2:=(-z,z)$ are $\Var$-balanced. Next, consider a continuous generalized deviation measure given by $D_\alpha(U)=\operatorname{CVaR}_\alpha(U-\E U)$ for some $\alpha\in (0,1)$. Using monotonicity and cash-additivity of $\operatorname{CVaR}_\alpha$, for $\lambda=(1,0)$ we have $D_\alpha(\lambda^\top X\mid Y\in A_2)=D_\alpha(Y\mid Y\in A_2)\leq z$ and $D_\alpha(\lambda^\top X\mid Y\in A_1)= D_\alpha(Y\mid Y\in A_1)\to\infty$, as $\alpha\downarrow0$, so the two intervals are not $D_{\alpha}$-balanced for sufficiently small $\alpha\in (0,1)$.
\end{example}

\subsection{Mixture-independent dispersion measures}\label{sec:Baxioms}

In this section, we introduce a different class of dispersion measures called mixture-independent dispersion measures, see \citet{HersteinMilnor1953}. We set $\mathcal X=\bigcap_{p\ge1}L^p(\Omega,\mathcal F,\mathbb P)$ and recall that $\cX_0=\{U\in\cX:\E[U]=0\}$. For $\theta\in(0,1)$ and $U,V\in\cX$, we use $U\oplus_\theta V$ to denote a random variable with distribution function $\theta F_U+(1-\theta)F_V$; note that this is a mixture of laws rather than a pointwise convex combination of $U$ and $V$. We impose the following assumptions on $D\colon\cX\to[0,\infty)$:

\begin{itemize}[leftmargin=*, labelindent=0pt, align=left, labelwidth=\widthof{\textbf{(B.1)}}, labelsep=0.5em]
\item[\textbf{(\namedlabel{B.1}{B.1})}] \emph{Mixture independence:} for all $U,V,W\in\cX_0$ and $\theta\in(0,1)$,
\[
D(U)\ge D(V)\quad\Longleftrightarrow\quad D(U\oplus_\theta W)\ge D(V\oplus_\theta W).
\]
\item[\textbf{(\namedlabel{B.2}{B.2})}] \emph{Moment continuity:} for all $U\in\cX$ and sequences $(U_n)_{n\in\bN}$, where $U_n\in\cX$,
\[
\E|U_n-U|^p\to 0 \textrm{ for every $p\ge1$} \Longrightarrow D(U_n)\to D(U).
\]
\end{itemize}

A dispersion measure satisfying \eqref{B.1}--\eqref{B.2} is called \emph{mixture-independent}. Assumption \eqref{B.1} requires dispersion rankings to be preserved when the same centered law is mixed with both variables using the same weight. Assumption \eqref{B.2} imposes the natural topology on $\cX$, linked to $L^p$-norm convergence. To better understand the role of centering in \eqref{B.1}, note that for variance we get
\begin{equation}\label{eq:covariance_mixture}
    \operatorname{Var}(U\oplus_\theta W) = \theta\operatorname{Var}(U)+(1-\theta)\operatorname{Var}(W)+ \theta(1-\theta)(\E U - \E W)^2,
\end{equation}
which implies that variance is affine under mixtures on $\cX_0$, but not on the whole of $\cX$; equivalently, one may restrict attention to random variables with a common mean.

\begin{example}[Mixture-independent dispersion measures]\label{ex:practical2}
 It is easy to show that variance, standard deviation, and mean absolute deviation are mixture-independent dispersion measures. To show mixture independence, let $U,W\in\cX_0$ and $\theta\in(0,1)$. Then $U\oplus_\theta W$ is centered, and for $p\ge1$, we get $\E|U\oplus_\theta W|^p=\theta\,\E|U|^p+(1-\theta)\,\E|W|^p$, 
which combined with~\eqref{eq:covariance_mixture} implies~\eqref{B.1} for all three measures. Assumption \eqref{B.2} follows directly from the continuity of $L^p$-norms, for $p\ge 1$. 
\end{example}

\begin{remark}[Generalized deviation measures vs mixture-independent dispersion measures]
The classes of {\it generalized deviation measures} and {\it mixture-independent dispersion measures} are not nested. Indeed, variance is mixture-independent but fails \eqref{A.1}. In contrast, the Gini deviation is not mixture-independent as it fails \eqref{B.1}. To see this, let $U$ take the values $\pm3/4$ with equal probabilities, and let $V$ take values $(-1,0,1)$ with probabilities $(1/4,1/2,1/4)$. Then, $D_{\operatorname{Gini}}(U)=D_{\operatorname{Gini}}(V)=3/8$, $\E|U|=3/4$, and $\E|V|=1/2$. Taking $W=0$ and $\theta\in (0,1)$, we get
\[
D_{\operatorname{Gini}}(U\oplus_\theta W)=\theta^2 D_{\operatorname{Gini}}(U)+\theta(1-\theta) \E|U|\neq \theta^2D_{\operatorname{Gini}}(V)+\theta(1-\theta)\E|V| = D_{\operatorname{Gini}}(V\oplus_\theta W),
\]
which directly violates \eqref{B.1}. 
\end{remark}

Notably, mixture independence imposes an expected-score representation obtained using the classical mixture-space theorem of \citet{HersteinMilnor1953}, see Lemma~\ref{lm:centered-score}, which is helpful in the proofs. Now, we show an analog of Theorem~\ref{thm:general-deviation} for mixture-independent measures.

\begin{theorem}\label{thm:variance-characterization}
Let $X\sim N_d(\mu,\Sigma)$, $d\geq2$, and $Y=a^\top X$. Assume $D$ is a dispersion measure satisfying \emph{\eqref{B.1}--\eqref{B.2}} and the intervals $A_1,A_2\in S$ are $D$-balanced, that is, we have 
\[
D(\lambda^\top X\mid Y\in A_1)=D(\lambda^\top X\mid Y\in A_2),\qquad \textrm{for all }\lambda\in\R^d.
\]
Then, $A_1$ and $A_2$ are $\Var$-balanced, and we have $\Cov(X\mid Y\in A_1)=\Cov(X\mid Y\in A_2)$.
\end{theorem}

\begin{proof}
Let $(U_1,U_2,N)$ be as in Proposition~\ref{prop:reduction}. Then, by Proposition~\ref{prop:reduction}, we get
\begin{equation}\label{eq:eps-balance2}
D(tU_1+sN)=D(tU_2+sN),\quad t\in \bR,\, s\geq 0.
\end{equation}
Using the expected-score type representation considered in \citet{HersteinMilnor1953}, we get that there exist $\psi:\bR\to\bR$ and $g: I\to [0,\infty)$, where $I=\{\E\psi(U):U\in\cX_0\}$, such that $D(U)=g(\bE\psi(U-\E U))$, where $g$ is continuous and strictly increasing and $\psi$ is continuous and has at most polynomial growth; see Lemma~\ref{lm:centered-score} for details. Thus, noting that $tU_i+sN\in\cX_0$ for any $t\in \bR$ and $s\geq 0$, and using the monotonicity of $g$, we can rewrite \eqref{eq:eps-balance2} as
\begin{equation}\label{eq:score-balance}
\E\psi(tU_1+sN)=\E\psi(tU_2+sN),\qquad t\in\R,\ s\ge0.
\end{equation}
Now, for $s>0$, let
\begin{equation}\label{eq:psi-s-def}
\psi_s(x):=\E\psi(x+sN),\qquad x\in\bR.
\end{equation}
For a fixed $x\in\bR$, by writing the expectation in $\psi_s(x)$ as an integral with respect to the density of $N$, and recalling that $N\sim N(0,1)$, we obtain
\begin{equation}\label{eq:psi_s_exp}
\psi_s(x)=\int_\bR\psi(x+sy)\phi(y)dy=\int_\bR\psi(sy)\phi(y-\tfrac{x}{s})dy=e^{-\frac{x^2}{2s^2}}\,\E\big[\psi(sN)\,e^{xN/s}\big],
\end{equation}
where $\phi$ is the standard normal density. Now, for a fixed $R>0$, consider $x\in \mathbb{R}$ such that $|x|<sR$. The $k$th derivative of $x\mapsto \psi(sN)e^{xN/s}$ equals $\psi(sN)s^{-k}N^ke^{xN/s}$, which is uniformly bounded by an integrable random variable $|\psi(sN)|s^{-k}|N|^ke^{R|N|}$; note that $\psi$ has at most polynomial growth. Consequently, by the dominated convergence theorem, $x\mapsto\E[\psi(sN)e^{xN/s}]$ is $k$-times differentiable on $(-sR,sR)$, and by \eqref{eq:psi_s_exp}, so is $\psi_s$. As $k$ and $R$ were arbitrary, we get that $\psi_s$ is infinitely differentiable on $\bR$.

Next, for any $k\in\bN$, differentiating under the middle integral in \eqref{eq:psi_s_exp}, which is justified by an analogous bound, and noting that $\frac{d^k}{dx^k}\phi(y-\tfrac{x}{s})=s^{-k}q_k(y-\tfrac{x}{s})\phi(y-\tfrac{x}{s})$ for some polynomial $q_k$, after changing variables back, we get $\psi_s^{(k)}(x)=s^{-k}\,\E\big[\psi(x+sN)\,q_k(N)\big]$, $x\in\bR$. Consequently, since $N$ has finite moments and $\psi$ has at most polynomial growth, $\psi_s^{(k)}$ also has at most polynomial growth on $\bR$. 

Now, since $U_i$ and $N$ are independent and $\psi(tU_i+sN)$ is integrable (as $tU_i+sN$ has moments of all orders and $\psi$ has at most polynomial growth), by Fubini's theorem we get $\E\psi(tU_i+sN)=\E\psi_s(tU_i)$ for $t\in\bR$. Thus, using the dominated convergence theorem to differentiate under the expectation, we get
\[
\tfrac{d^k}{dt^k}\E\psi(tU_i+sN)\mid_{t=0}=\tfrac{d^k}{dt^k}\E\psi_s(tU_i)\mid_{t=0}=\psi_s^{(k)}(0)\,\E U_i^k,\qquad k\in\bN,\, i=1,2;
\]
here, we used the facts that the $k$th derivative of $t\mapsto\psi_s(tU_i)$ is equal to $U_i^k\,\psi_s^{(k)}(tU_i)$ and the random variable $\sup_{|t|\leq 1}|U_i^k\psi_s^{(k)}(tU_i)|$ is bounded by a multiple of $|U_i|^k(1+|U_i|)^n$, for some $n\in\bN$, which has finite expectation as $U_i\in \cX_0$, so that the dominated convergence theorem can be used in a neighborhood of $0$.  Consequently, differentiating \eqref{eq:score-balance} with respect to $t$, we get
\begin{equation}\label{eq:moment-derivative_g}
\psi_s^{(k)}(0)\big(\E U_1^k-\E U_2^k\big)=0,\qquad k\in\bN.
\end{equation}
In particular, for $k=2$, recalling that $\E U_i=0$, we get
\begin{equation}\label{eq:moment-derivative}
\psi_s^{(2)}(0)\big(\Var(U_1)-\Var(U_2)\big)=0.
\end{equation}
Let us now assume that $\Var (U_1)\ne\Var (U_2)$ as otherwise the proof is concluded. We show that this leads to a contradiction with \eqref{eq:moment-derivative}, that is, we show that there exists $s>0$ such that $\psi_s^{(2)}(0)\neq 0$. Writing $\psi_s(x)=\int_\bR\psi(z)\,p_s(z-x)\,dz$ with $p_s(u):=\tfrac1s\phi(\tfrac us)$, and noting that the Gaussian kernel satisfies the heat equation $\tfrac{d}{ds}p_s(u)=s\,p_s^{(2)}(u)$, $u\in\bR$, $s>0$, see, e.g.,~\cite[Section~4.3]{KarShr1991}, differentiation under the integral sign (justified by the polynomial growth of $\psi$ and the Gaussian decay of all derivatives of $p_s(u)$ with respect to $s$ and $u$, locally uniformly in $(s,x)\in(0,\infty)\times\bR$) yields
\begin{equation}\label{eq:heat-derivatives}
\tfrac{d}{ds}\psi_s^{(k)}(x)=s\,\psi_s^{(k+2)}(x),\qquad k\in\bN\cup\{0\},\ x\in\bR,\ s>0.
\end{equation}
Combining \eqref{eq:moment-derivative} with \eqref{eq:heat-derivatives}, for $k=0$ and $x=0$, we get
\begin{equation}\label{eq:der.zero1}
\tfrac{d}{ds}\psi_s(0)=s\,\psi^{(2)}_s(0)=0, \quad s>0.
\end{equation}
From \eqref{eq:der.zero1}, recalling \eqref{eq:psi-s-def}, we get that $\E\psi(sN)=\E\psi(N)$ for $s>0$. As $sN\in \cX_0$ for $s>0$, this implies
\begin{equation}\label{eq:S.invariant}
D(sN)=g(\E\psi(sN))=g(\E\psi(N))=D(N),\quad s>0.
\end{equation}
On the other hand, from \eqref{B.2}, noting that for any $p\geq1$ we have $\E|sN-0|^p=s^p\,\E|N|^p\to0$, as $s\to 0$, we get $D(sN)\to D(0)$, as $s\to 0$. Using \eqref{eq:S.invariant}, this implies $D(N)=0$, which contradicts the non-degeneracy assumption. Consequently, we must have $\Var(U_1)=\Var(U_2)$, which concludes the proof due to \eqref{eq:iff.first} and \eqref{eq:balance.pre}.
\end{proof}

Note that the proof of Theorem \ref{thm:variance-characterization} requires $d\geq 2$ in order to apply Proposition~\ref{prop:reduction}; see Example~\ref{ex:cumulant} for a counterexample when $d=1$. Furthermore, one can show that assuming only \eqref{B.2} in the body of Theorem \ref{thm:variance-characterization} is insufficient, see Example~\ref{ex:outside} for a counterexample when \eqref{B.1} does not hold. Next, we show that the existence of non-trivial $D$-balance for a mixture-independent dispersion measure imposes a specific type of structure on this measure; that is, the measure orders random variables in the same way that variance does. For brevity, given a benchmark $Y$, we say that intervals $A_1, A_2\in S$ are non-reflective if $A_1\neq 2\E Y-A_2$.

\begin{theorem}\label{thm:variance-characterization2}
Let $X\sim N_d(\mu,\Sigma)$, $d\geq2$, and $Y=a^\top X$. Assume $D$ is a dispersion measure satisfying \emph{\eqref{B.1}--\eqref{B.2}} and the distinct non-reflective intervals $A_1,A_2\in S$ are $D$-balanced. Then, there is a strictly increasing function $h:[0,\infty)\to[0,\infty)$ such that $D(U)=h(\Var(U))$, $U\in\cX$.
\end{theorem}

\begin{proof}
Let $A_1,A_2\in S$ be distinct, non-reflective, and $D$-balanced. Following the proof of Theorem \ref{thm:variance-characterization}, and using the same notation, we get that the function $\psi_s(x)=\E\psi(x+sN)$ is infinitely differentiable, $\Var(U_1)=\Var(U_2)$, and \eqref{eq:moment-derivative_g}--\eqref{eq:heat-derivatives} hold. Applying Lemma~\ref{lm:interval-moments} to the benchmark random variable $Y$, we get
\begin{equation}\label{eq:U34}
\E U_1^3\neq\E U_2^3 \quad\textrm{and}\quad \E U_1^4\neq\E U_2^4. 
\end{equation}
Combining \eqref{eq:U34} and \eqref{eq:moment-derivative_g}, we get $\psi_s^{(3)}(0)=\psi_s^{(4)}(0)=0$ for all $s>0$. Furthermore, from \eqref{eq:heat-derivatives}, with $x=0$, we get $s\,\psi_s^{(k+2)}(0)=\frac{d}{ds}\psi_s^{(k)}(0)$ for all $s>0$ and $k\in\bN$, so that $\psi_s^{(k)}(0)=0$ for all $s>0$ implies $\psi_s^{(k+2)}(0)=0$ for all $s>0$. Taken together, by induction starting from $k=3$ and $k=4$, for $s>0$ and $k\geq 3$, this implies
\begin{equation}\label{eq:all-derivatives}
\psi_s^{(k)}(0)=0.
\end{equation}

Let us now expand \eqref{eq:psi_s_exp} using power series. For any $x\in\bR$,  noting that $\bE[|\psi(sN)|\,e^{|x||N|/s}]<\infty$ and using expansion
\[
\textstyle \psi(sN)e^{xN/s}=\sum_{k\ge0}\psi(sN)\frac{N^k}{s^kk!}\,x^k,
\]
we get that the function $x\mapsto\E[\psi(sN)e^{xN/s}]$ expands into a power series converging on $\bR$. Since the function $x\mapsto e^{-x^2/(2s^2)}$ is also power convergent, so is the product $x\mapsto \psi_s(x)$. Consequently, considering the Taylor expansion at $0$ of $\psi_s$, by \eqref{eq:all-derivatives}, we get
\begin{equation}\label{eq:psi-s-quadratic}
\psi_s(x)=\psi_s(0)+\psi_s^{(1)}(0)\,x+\tfrac12\psi_s^{(2)}(0)\,x^2,\qquad x\in\bR,\ s>0.
\end{equation}
Evaluating \eqref{eq:psi-s-quadratic} at $x=\pm1$ gives
\[
\psi_s^{(1)}(0)=\frac{\psi_s(1)-\psi_s(-1)}{2},\qquad
\tfrac12\psi_s^{(2)}(0)=\frac{\psi_s(1)+\psi_s(-1)}{2}-\psi_s(0).
\]
By the dominated convergence theorem, we get that $\psi_s(x)=\E\psi(x+sN)\to\psi(x)$ as $s\downarrow0$ for every $x\in\bR$. Thus, by letting $s\downarrow0$ in \eqref{eq:psi-s-quadratic}, we obtain
\[
\psi(x)=\psi(0)+b\,x+c\,x^2,\qquad x\in\bR,
\]
where $b:=\tfrac{\psi(1)-\psi(-1)}{2}$ and $c:=\tfrac{\psi(1)+\psi(-1)}{2}-\psi(0)$.

Now, let $U\in\cX$. Since $\E[U-\E U]=0$ and $\E(U-\E U)^2=\Var(U)$, we get $\E\psi(U-\E U)=\psi(0)+c\Var(U)$, and by Lemma~\ref{lm:centered-score}, we have
\begin{equation}\label{eq:D-through-variance}
D(U)=g\big(\psi(0)+c\Var(U)\big),\qquad U\in\cX.
\end{equation}
As $D$ is non-degenerate, we have $g(\psi(0))=D(0)=0<D(N)=g(\psi(0)+c)$. This implies that $c>0$, as $g$ is strictly increasing. Finally, considering $h(v):=g(\psi(0)+cv)$, $v\in\bR_{+}$, which is strictly increasing on $[0,\infty)$, and using \eqref{eq:D-through-variance}, we get $D(U)=h(\Var(U))$ for all $U\in\cX$, which concludes the proof.
\end{proof}
The characterization in Theorem~\ref{thm:variance-characterization2} is stronger than the conclusion of Theorem~\ref{thm:variance-characterization}. The former theorem shows that $D$ is a function of variance, while the latter only states that $D$-balance implies $\Var$-balance. We note that for generalized deviation measures considered in Section~\ref{sec:Aaxioms}, the existence of $D$-balance does not impose variance-like structure on $D$ even if two distinct, non-reflective intervals are $D$-balanced; see Example~\ref{ex:max-deviation}.

\begin{remark}[Reflective intervals]\label{pr:reflected-balance}
Assume \eqref{B.1}--\eqref{B.2} and let $A_1,A_2\in S$ be distinct and reflective, that is $A_1=2\E Y-A_2$. Then, it is easy to check that $A_1$ and $A_2$ are $D$-balanced if and only if $D(U)=D(-U)$ for every $U\in\cX$. Indeed, let the random vector $(U_1,U_2,N)$ be defined as in Proposition~\ref{prop:reduction}. By the symmetry of $Y-\E Y$ and $N$, we get $tU_2+sN\stackrel d=-(tU_1+sN)$, so $D(U)=D(-U)$ implies $D$-balance. Conversely, let $\psi$ and $\psi_s$ be defined as in the proof of Theorem~\ref{thm:variance-characterization2}. For odd $k\in\bN$ and $s>0$, recalling \eqref{eq:moment-derivative_g}, we get $\E U_2^k=(-1)^k\E U_1^k$, which implies $\psi_s^{(k)}(0)\,\E U_1^k=0$. By Lemma~\ref{lm:interval-moments}, $\E U_1^3\neq\E U_2^3=-\E U_1^3$, so $\E U_1^3\neq0$, and consequently $\psi_s^{(3)}(0)=0$. Then, following the same reasoning as in the proof of Theorem~\ref{thm:variance-characterization2}, we get $\psi_s^{(k)}(0)=0$ for all odd $k\ge3$, and $\psi_s(x)-\psi_s(-x)=2\psi_s^{(1)}(0)\,x$. Letting $s\downarrow0$, we obtain $\psi(x)-\psi(-x)=2bx$ for some $b\in\bR$. This implies $\E\psi(U-\E U)=\E\psi(-(U-\E U))$ for every $U\in\cX$, which is equivalent to $D(U)=D(-U)$, see Lemma~\ref{lm:centered-score}.
\end{remark}

\begin{remark}[Borel conditioning]\label{rm:borel}
Note that in the proofs of Theorems~\ref{thm:general-deviation}, \ref{thm:variance-characterization} and \ref{thm:variance-characterization2}, the interval structure of $A_1$ and $A_2$ is used only through Lemma~\ref{lm:interval-moments}. Thus, Theorems~\ref{thm:general-deviation} and~\ref{thm:variance-characterization} remain valid for arbitrary Borel sets $A_1$ and $A_2$ with $\bP[Y\in A_1]>0$ and $\bP[Y\in A_2]>0$; note that the proofs of Proposition~\ref{prop:conditional-covariance} and Proposition~\ref{prop:reduction} hold for arbitrary $A$, $A_1$, $A_2$ such that $\bP[Y\in A]>0$, $\bP[Y\in A_1]>0$, and $\bP[Y\in A_2]>0$, and that, in the proof of Theorem~\ref{thm:general-deviation}, we still have $\E e^{\eta U_i^2}<\infty$, $i=1,2$, for sufficiently small $\eta>0$, so that \cite[Corollary~2.2]{CheNil2022} can be applied. Moreover, Theorem~\ref{thm:variance-characterization2} extends to Borel sets provided that $\E U_1^3\neq\E U_2^3$ and $\E U_1^4\neq\E U_2^4$. That said, unlike for intervals, inequalities $\E U_1^3\neq\E U_2^3$ and $\E U_1^4\neq\E U_2^4$ need not follow from $A_1$ and $A_2$ being distinct and non-reflective; see Example~\ref{ex:borel-balance}.
\end{remark}

\section{Full-set population partitioning and 20/60/20 split uniqueness}\label{S:population.partitioning}
In this section, we turn from the balance between two conditioning intervals to the balance across a quantile-based full partition of $\Omega$ into $k\in\bN$ sets, that is, we consider conditioning events of the form $\{Y\in A_i\}$, $i=1,\ldots,k$, where $k\geq 3$, $\bigcup_{i=1}^{k}A_i=\bR$ up to a finite set, and $A_i\cap A_j=\emptyset$ for $i\neq j$. Fix a sequence of probability levels $p=(p_1,\ldots,p_{k-1})$, where $0=:p_0<p_1<\cdots<p_{k-1}<p_k:=1$, and set
\[
A_i:=(F_Y^{-1}(p_{i-1}),F_Y^{-1}(p_i)) \quad \textrm{for $i=1,\ldots,k$};
\]
note that $\bP[Y\in A_i]=p_i-p_{i-1}$, $i=1,\ldots,k$, $F_Y^{-1}(0)=-\infty$, and $F_Y^{-1}(1)=\infty$, so that the events $\{Y\in A_i\}$ form a full partition of $\Omega$. In this section, given dispersion $D$, we say that the partition $p$ is $D$-balanced if $A_i$ and $A_j$ are $D$-balanced for any pair $i,j=1,2,\ldots,k$. 

As mentioned in Example~\ref{ex:variance.D}, for $k=3$ and $D\equiv \Var$, the balanced partition is described by the Gaussian 20/60/20 rule. For completeness, let us recall \citet[Theorem~3.1]{JaworskiPitera2016} in a slightly strengthened form; see also \citet{JaworskiPitera2020}.

\begin{theorem}[The 20/60/20 rule]\label{th:206020}
Let $X\sim N_d(\mu,\Sigma)$, $d\geq2$, and $Y=a^\top X$. For $k=3$, the identity
\begin{equation}\label{eq:206020-cov}
\Cov(X\mid Y\in A_1)=\Cov(X\mid Y\in A_2)
=\Cov(X\mid Y\in A_3)
\end{equation}
holds if and only if $p=(q_*,1-q_*)$, where $q_*:=\Phi(-z_*)\approx0.1980896160$ and $z_*>0$ is the unique positive solution to $\phi(z_*)\bigl(1-2\Phi(-z_*)\bigr)=z_*\Phi(-z_*)$; here $\phi$ and $\Phi$ are the standard normal probability density and cumulative distribution function.
\end{theorem}

 Note that the original result concerns symmetric splits, that is, splits $p=(p_1,p_2)$ such that $p_2=1-p_1$. This entails no loss of generality, since $r\mapsto\Var(Y\mid Y<r)$ is strictly increasing, see Step~1 in the proof of Lemma~\ref{lm:interval-moments}, and $\Var(Y\mid Y>\ell)=\Var(Y\mid Y<2\mu_Y-\ell)$, so that the equality of conditional variances on $A_1$ and $A_3$ forces $p_2=1-p_1$. From Theorem~\ref{thm:general-deviation} and Theorem~\ref{thm:variance-characterization}, combined with Theorem~\ref{th:206020}, we immediately conclude that the split close to 20/60/20 is the only split under which $D$-balance can be achieved for two broad classes of dispersion measures $D$ introduced in Section~\ref{sec:dispersion}. This is summarized in Corollary~\ref{rm:partition-balance}.

\begin{corollary}[Uniqueness of dispersion-balanced population split]\label{co:population-balance}\label{rm:partition-balance}
Let $X\sim N_d(\mu,\Sigma)$, $d\ge2$, $Y=a^\top X$, and let $k=3$. Assume that $D$ is a dispersion measure satisfying either \eqref{A.1}--\eqref{A.3} or \eqref{B.1}--\eqref{B.2}. Then, if the partition $p$ is $D$-balanced, we have $p=(q_*,1-q_*)$, where $q_*\approx 0.198$.
\end{corollary}

Notably, in contrast to Theorem~\ref{th:206020}, Corollary~\ref{rm:partition-balance} indicates that 20/60/20 is the only balanced split, not relying on the fact that the dispersion measure is equal to variance. Also, we note that finer balanced partitions were discussed in \citet[Remark~3]{JaworskiPitera2016}. For illustration, see Table~\ref{T:partition.ratios}, where numerical approximations of partitioning sets probabilities are provided; they are obtained by matching the conditional variances of symmetric standard normal intervals. 

Again, by Theorem~\ref{thm:general-deviation} and Theorem~\ref{thm:variance-characterization}, these are the only partitions that can be $D$-balanced, since the $\Var$-balanced partition is unique for every $k$. Indeed, by Step~1 in the proof of Lemma~\ref{lm:interval-moments}, the consecutive cut points determined by a common conditional variance $v_0$ are strictly increasing in $v_0$, while $\ell\mapsto\Var(Y\mid Y>\ell)$ is strictly decreasing, so that at most one $v_0$ is admissible.

\begin{table}[htbp]
\centering
\caption{Approximate partitioning probabilities (in \%) for variance-balanced Gaussian partitions, see \citet[Remark~3]{JaworskiPitera2016} for details.}\label{T:partition.ratios}
\begin{tabular}{cc}
\toprule
Groups & Probabilities from lower to upper tail\\
\midrule
2 & $50.00/50.00$\\
3 & $19.81/60.38/19.81$\\
4 & $7.45/42.55/42.55/7.45$\\
5 & $2.75/24.23/46.03/24.23/2.75$\\
6 & $1.00/12.33/36.67/36.67/12.33/1.00$\\
7 & $0.37/5.85/24.52/38.52/24.52/5.85/0.37$\\
\bottomrule
\end{tabular}
\end{table}

\section{Examples}\label{sec:examples}
In this section we present examples that distinguish covariance rigidity from functional identification and illustrate why the dimension and interval assumptions are necessary.

\begin{example}[Balance in the univariate setup]\label{ex:cumulant} We show that in the univariate setup ($d=1$) there exist a  dispersion measure $D$ and $D$-balanced sets on which the $\Var$-balance condition does not hold. Let $d=1$, $X\sim N(0,1)$, and $Y=X$. Fix $\cX=\bigcap_{p\ge1}L^p$ and set
\[
D(U):=\E(U-\E U)^4;
\]
note that $D$ is a mixture-independent dispersion measure, that is, \eqref{B.1}--\eqref{B.2} hold. Let us show that there exists $z>0$ such that, for $A^z_1:=(-z,z)$ and $A^z_2:=(z,\infty)$, we get $D(X\mid Y \in A^z_1)=D(X\mid Y\in A^z_2)$ while $\Var(X\mid Y \in A^z_1)\neq \Var(X\mid Y\in A^z_2)$. Consider the continuous map $f(z):= D(X\mid Y\in A^z_1)-D(X\mid Y\in A^z_2)$, $z>0$. By direct calculations, noting that $\E[X^4]=3$ and $D(X\mid Y\in A^z_2)<48/z^4$, we get that $\lim_{z\to\infty}f(z)>0$ and $\lim_{z\to 0^+}f(z)<0$. Thus, by continuity of $f$, there is $z_0>0$ such that $f(z_0)=0$, that is, $A^{z_0}_1$ and $A^{z_0}_2$ are $D$-balanced. On the other hand, $\Var(X\mid Y\in A^{z_0}_{1})\neq \Var(X\mid Y\in A^{z_0}_{2})$; this follows, e.g., from \eqref{eq:fourth-separation}, as the intervals are neither identical nor reflections of each other. Thus, the assumption $d\geq2$ in Theorem~\ref{thm:variance-characterization} is necessary.
\end{example}

\begin{example}[Balance outside the structural classes]\label{ex:outside}
We show an example of a dispersion measure outside the structural classes considered in this paper for which $D$-balance does not imply $\Var$-balance. Let $d=2$, $X\sim N(0,I_2)$, and $Y=X_1$. For $\cX=\bigcap_{p\ge1}L^p$ and $\varepsilon>0$, let
\[
D_\varepsilon(U):=\Var(U)+\varepsilon\,|\kappa_3(U)|^{2/3},\qquad \kappa_3(U):=\E(U-\E U)^3 ;
\]
note that $D_\varepsilon$ is a dispersion measure that satisfies \eqref{B.2} but not \eqref{B.1}. Let us now show that, for every $z>z_*$, with $z_*$ as in Theorem~\ref{th:206020}, there exists $\varepsilon>0$ such that $A^{z}_1:=(-z,z)$ and $A^{z}_2:=(z,\infty)$ are $D_{\varepsilon}$-balanced. Fix $z>z_*$ and $\varepsilon:=\big(\Var(U_1)-\Var(U_2)\big)\,|\kappa_3(U_2)|^{-2/3}$, where $U_i$, for $i=1,2$, are random variables that have the conditional law of $Y-\E[Y\mid Y\in A^{z}_i]$ given $\{Y\in A^{z}_i\}$. Note that $\varepsilon>0$ for $z>z_*$, as $\Var(U_1)>\Var(U_2)$ and $\kappa_3(U_2)>0$; the latter inequality follows from the identity $\kappa_3(U_2)=h''(z)$, which can be obtained by direct calculations, and the strict convexity of the standard normal hazard rate $h$, see e.g.~\cite[Theorem~9]{GasUtz2014}. Then, for $\lambda=(t,s)\in\bR^2$, using the same reasoning as in the proof of Proposition~\ref{prop:reduction} and noting that the second and third central moments are additive for independent random variables, we get $D_\varepsilon(\lambda^\top X\mid Y\in A^{ z}_i)=D_\varepsilon(tU_i+sN)=t^2D_\varepsilon(U_i)+s^2$, 
where $N\sim N(0,1)$ is independent of $(U_1,U_2)$. By direct calculations, noting that $\kappa_3(U_1)=0$, by symmetry of $U_1$, we get $D_\varepsilon(\lambda^\top X\mid Y\in A^{ z}_1)-D_\varepsilon(\lambda^\top X\mid Y\in A^{ z}_2)=t^2(\Var(U_1)-\Var(U_2)-\varepsilon\,|\kappa_3(U_2)|^{2/3})=0$. On the other hand, recalling that $z>z_*$ and using Theorem~\ref{th:206020}, we get that $A^{z}_1$ and $A^{z}_2$ are not $\Var$-balanced.
\end{example}

\begin{example}[Balance for a measure not determined by the variance]\label{ex:max-deviation}
We show an example of a generalized deviation measure that is not a function of variance, that is, we show that the analogue of Theorem~\ref{thm:variance-characterization2} does not hold for this class of measures. Let $d=2$, $X\sim N(0,I_2)$, and $Y=X_1$. For $\cX=L^2$ and $\varepsilon>0$, let
\[
D_\varepsilon(U):=\max\bigl\{\sqrt{\Var(U)},\ \varepsilon\,\E|U-\E U|\bigr\};
\]
note that $D_\varepsilon$ satisfies \eqref{A.1}--\eqref{A.3} as a maximum of two continuous generalized deviation measures. Let us now show that there exists $\varepsilon>1$ such that the sets $A_1^{z_*}:=(-z_*,z_*)$ and $A_2^{z_*}:=(z_*,\infty)$ are $D_\varepsilon$-balanced, where $z_*$ is as in Theorem~\ref{th:206020}; as $D_\varepsilon(U)=D_\varepsilon(-U)$, the balance will be also achieved when we replace $A_1^{z_*}$ with $A_3^{z_*}:=(-\infty,-z_*)$, so that this will show that the full 20/60/20 split is $D_\varepsilon$-balanced. For $i=1,2$, let $U_i$ be a random variable that has the conditional law of $Y-\E[Y\mid Y\in A_i^{z_*}]$ given $\{Y\in A_i^{z_*}\}$. Then, for $\lambda=(t,s)\in\bR^2$, using the same reasoning as in the proof of Proposition~\ref{prop:reduction}, we get $D_\varepsilon(\lambda^\top X\mid Y\in A_i^{z_*})=D_\varepsilon(tU_i+sN)$, where $N\sim N(0,1)$ is independent of $(U_1,U_2)$. By Theorem~\ref{th:206020}, we get $v:=\Var(U_1)=\Var(U_2)$. Thus, by the Cauchy--Schwarz inequality, we get $\E|tU_i+sN|/\sqrt{vt^2+s^2}<1$ for all $(t,s)\neq(0,0)$; note that the inequality is strict since $tU_i+sN$ has an absolutely continuous distribution. Since the map $(t,s)\mapsto \E|tU_i+sN|/\sqrt{vt^2+s^2}$ is continuous on the unit circle $S:=\{(t,s)\in\bR^2 \mid t^2+s^2=1\}$, by compactness, we get $c:=\max_{i\in \{1,2\}}\max_{(t,s)\in S}\{ \E|tU_i+sN|/\sqrt{vt^2+s^2}\}<1$. Consequently, by homogeneity, for $\varepsilon\in(1,1/c]$ we get $D_\varepsilon(tU_i+sN)\geq \sqrt{\Var(tU_i+sN)}=\sqrt{vt^2+s^2}$ as well as $D_\varepsilon(tU_i+sN)\leq \sqrt{vt^2+s^2}\max\{1,\varepsilon c\}=\sqrt{vt^2+s^2}$, for $(t,s)\in\bR^2$ and $i=1,2$. This implies $D_{\varepsilon}(tU_i+sN)=\sqrt{vt^2+s^2}$, for $(t,s)\in\bR^2$ and $i=1,2$. In particular, we get that $A_1^{z_*}$ and $A_2^{z_*}$ are $D_\varepsilon$-balanced. On the other hand, if $V$ takes the values $\pm1$ with equal probabilities, then $\Var(V)=\Var(N)=1$ while $D_\varepsilon(V)=\varepsilon>1=D_\varepsilon(N)$, so that $D_\varepsilon$ is not determined by the variance.
\end{example}

\begin{example}[Balance under Borel conditioning]\label{ex:borel-balance}
We show that for Borel sets that are not intervals, one can find a mixture-independent measure that is not a function of variance. Let $d=2$, $X\sim N(0,I_2)$, and $Y=X_1$. For $\cX=\bigcap_{p\ge1}L^p$, let
\[
D(U):=\sqrt{\E\big[(U-\E U)_+^2\big]+2\,\E\big[(U-\E U)_-^2\big]};
\]
note that $D$ satisfies \eqref{B.1}--\eqref{B.2}. Fix $z:=\sqrt{(2\log 2)/3}$, and consider sets $A^z_1:=(-2z,-z)\cup(z,2z)$ and $A^z_2:=\bR\setminus A^z_1$. Note that $A^z_1$ and $A^z_2$ are distinct and non-reflective. By direct calculations, noting that $\phi(z)=2\phi(2z)$, we get $\Var(Y\mid Y\in A^z_1)=\Var(Y\mid Y\in A^z_2)=1$, so that $A^z_1$ and $A^z_2$ are $\Var$-balanced. Consequently, noting that the conditional laws of $\lambda^\top X$ given $\{Y\in A^z_i\}$ are symmetric about $0$ and that $D(U)=\sqrt{3/2\Var(U)}$ for any $U\in\cX$ symmetric about $\E U$, we get $D(\lambda^\top X\mid Y \in A^z_1)=D(\lambda^\top X\mid Y\in A^z_2)$, for any $\lambda\in\bR^2$, so that $A^z_1$ and $A^z_2$ are $D$-balanced. However, $D$ is not a function of variance, as $\Var(V)=\Var(-V)$ while $D(V)\neq D(-V)$ for any $V\in\cX$ with $\E[(V-\E V)_+^2]\neq\E[(V-\E V)_-^2]$. Thus, the assumption that $A^z_1$ and $A^z_2$ are intervals in Theorem~\ref{thm:variance-characterization2} is necessary, even when the two sets form a partition; see also Remark~\ref{rm:borel}. Also, note that, by Theorem~\ref{thm:variance-characterization2} and Remark~\ref{pr:reflected-balance}, no two distinct intervals in $S$ are $D$-balanced for this measure.
\end{example}

\appendix
\section{Technical lemmas}\label{sec:appendix}\label{S:score.proof}\label{S:interval.proof}
We collect the auxiliary results used in Sections~\ref{sec:dispersion}--\ref{sec:examples}. 

\begin{lemma}[Wasserstein distance continuity for generalized deviation measures]\label{lm:wasserstein}
Assume that $D$ is a dispersion measure satisfying \emph{\eqref{A.1}--\eqref{A.3}}. Then, there exists $K>0$ such that for any $V,V'\in L^2$ we get $|D(V)-D(V')|\leq K\,\W_2(V,V')$.
\end{lemma}
\begin{proof}
As $D$ is non-degenerate and satisfies \eqref{A.3}, we get that $D$ is continuous at $0$. Therefore, directly from \eqref{A.3}, we get that there is $\delta>0$ such that for any $U\in L^2$ satisfying $\|U\|_2\leq\delta$, we have $D(U)\leq 1$. Thus, for any $W\in L^2$ such that $W\neq0$, by \eqref{A.1}, we get
\begin{equation}
\label{eq:bound}
D(W)=\tfrac{\|W\|_2}{\delta}\,D\left(\tfrac{\delta}{\|W\|_2}W\right)\leq\tfrac{\|W\|_2}{\delta}; 
\end{equation}
for $W=0$, inequality \eqref{eq:bound} is trivial. Now, let us fix $V',V\in L^2$. Using \eqref{eq:bound} and \eqref{A.2}, we get
\[
D(V)-D(V')=D\left(V'+(V-V')\right)-D(V')\leq D(V-V')\leq \tfrac{1}{\delta}\|V-V'\|_2.
\]
Thus, exchanging the roles of $V$ and $V'$ to get the reverse inequality and setting $K:=1/\delta$, we get
\begin{equation}\label{eq:norm}
    |D(V)-D(V')|\leq K\|V-V'\|_2.
\end{equation}
Now, due to the law invariance of $D$, we get $|D(V)-D(V')|=|D(\tilde V)-D(\tilde V')|$ for any $\tilde V,\tilde V'\in L^2$ such that $\tilde V\overset{d}{=}V$ and $\tilde V'\overset{d}{=}V'$, from which $|D(V)-D(V')|\leq K\,\W_2(V,V')$ follows.
\end{proof}
The following representation is an extension of the classical result on the expected utility theory; see e.g.~\cite{vonNeuMor1944,HersteinMilnor1953}.

\begin{lemma}[Expected-score representation]\label{lm:centered-score}\label{th:herstein}
For a dispersion measure $D$ satisfying \eqref{B.1}--\eqref{B.2} on $\mathcal X=\bigcap_{p\ge1}L^p(\Omega,\mathcal F,\mathbb P)$, there exist a continuous function $\psi:\R\to\R$ of at most polynomial growth and a continuous strictly increasing function $g:I\to[0,\infty)$, where $I=\{\E\psi(U):U\in\cX_0\}$, such that
\begin{equation}\label{eq:score-representation}
D(U)=g\bigl(\E\psi(U-\E U)\bigr),\qquad U\in\cX.
\end{equation}
\end{lemma}
\begin{proof}
The proof is a slight extension of the mixture-space theorem of \citet{HersteinMilnor1953} adjusted to our setup. Since $D$ is law invariant and translation invariant, it suffices to represent $D$ on $\cX_0$. For $U,V\in\cX_0$, we define $U\tilde{\oplus}_\theta V:=\1_{\{\Theta\le\theta\}}U+\1_{\{\Theta>\theta\}}V$, $\theta\in[0,1]$, where $\Theta$ is uniformly distributed on $(0,1)$ and independent of $(U,V)$; note that $U\tilde{\oplus}_\theta V \sim U\oplus_\theta V$ but in the operator $\tilde{\oplus}$ we enforce the explicit choice of $\Theta$, whose existence may be assumed without loss of generality due to law invariance and the standard atomless property of the underlying probability space. By \eqref{B.2}, the map $\theta\mapsto D(U\tilde\oplus_\theta V)$ is continuous on $[0,1]$ for any $U,V\in\cX_0$; note that for any $\theta,\theta'\in[0,1]$ and $p\geq1$, we get $\E|U\tilde\oplus_{\theta'} V-U\tilde\oplus_\theta V|^p=|\theta'-\theta|\,\E|U-V|^p$. Thus, recalling \eqref{B.1} and using the mixture-space theorem from \citet[Theorem~8]{HersteinMilnor1953}, we get that there exists a law-invariant function $u\colon\cX_0\to\bR$ such that $u(0)=0$ and $D(U)\ge D(V)$ if and only if $u(U)\ge u(V)$ as well as
\begin{equation}\label{eq:u.affine}
u(U\oplus_\theta V)=\theta u(U)+(1-\theta)u(V),\qquad U,V\in\cX_0,\ \theta\in[0,1].
\end{equation}
Consequently, there exists a strictly increasing function $g$ such that $g(u(U))=D(U)$, $U\in\cX_0$. As for any $U,V\in \cX_0$ the function $\theta\mapsto u(U\oplus_\theta V)$ is affine and $\theta\mapsto D(U\oplus_\theta V)$ is continuous, the sets $u(\cX_0)$ and $D(\cX_0)$ are intervals; thus, as $g$ is strictly increasing and maps $u(\cX_0)$ onto $D(\cX_0)$, both $g$ and $g^{-1}$ are continuous. Consequently, by \eqref{B.2}, for $V\in\cX_0$ and $(V_n)_{n\in\bN}$, where $V_n\in\cX_0$ and $\E|V_n-V|^p\to0$, as $n\to\infty$, for every $p\ge1$, we get
\begin{equation}\label{eq:u-continuity}
u(V_n)=g^{-1}(D(V_n))\to g^{-1}(D(V))=u(V),\quad \textrm{as } n\to\infty,
\end{equation}
that is, $u$ is moment continuous. Now, for $x\in\bR$ and $\theta_x:=1/(1+|x|)$, let
\[
Q_x:=x \tilde\oplus_{\theta_x} (-\sgn(x));
\]
note that $Q_x\in\cX_0$, $Q_0\equiv 0$, $|Q_x|\le1+|x|$. Let us also define
\begin{equation}\label{eq:psi-def}
\psi(x):=(1+|x|)\,u(Q_x)-|x|\,u(Q_1),\qquad x\in\bR.
\end{equation}
From the moment continuity of $u$, noting that for any sequence of real numbers $(x_n)_{n\in\bN}$ such that $x_n\to x$ for some $x\in\bR$, as $n\to\infty$, we get $Q_{x_n}\to Q_x$ (a.s.), as $n\to\infty$, and $|Q_{x_n}|\le1+\sup_{k\in\bN}|x_k|$, using the dominated convergence theorem, we get that $\psi$ is continuous.

Let us now show that for any $U\in\cX_0$ we have $\bE\psi(U)=u(U)$ and $\psi$ has at most polynomial growth. First, we show equality $\bE\psi(U)=u(U)$ on the space of random variables $U\in\cX_0$ attaining finitely many values, say $\bar\cX_0$. Let $U\in\bar\cX_0$ take values $x_1,\ldots,x_k$ with probabilities $p_1,\ldots,p_k>0$ for some $k\in\bN$. Then, for $\theta:=1/(1+\E|U|)$ and $z\in\bR$, as $\E U=0$ and $\bE U_{+}=\bE U_{-}$, we get
\begin{align*}
F_{U\oplus_\theta Q_1}(z)&= \theta F_U(z)+(1-\theta)\,F_{Q_1}(z)\\
&=\theta\big(F_U(z)+\E|U|\,F_{Q_1}(z)\big)\\
&=\theta\left(\textstyle\sum_{i=1}^kp_i\1_{\{z\ge x_i\}}+\bE U_+ F_{Q_1}(z)+\bE U_- F_{Q_1}(z)\right)\\
&=\theta\left(\textstyle\sum_{i=1}^kp_i\1_{\{z\ge x_i\}}+\tfrac{1}{2}\bE U_+ \left(\1_{\{z\geq -1\}}+\1_{\{z\geq 1\}} \right)+\tfrac{1}{2}\bE U_-\left(\1_{\{z\geq -1\}}+\1_{\{z\geq 1\}} \right)\right)\\
&=\theta\left(\textstyle\sum_{i=1}^kp_i\1_{\{z\ge x_i\}}+\bE U_+ \left(\1_{\{z\geq -1\}} \right)+\bE U_-\left(\1_{\{z\geq 1\}}\right) \right)\\
&=\textstyle \theta\sum_{i=1}^kp_i\big(\1_{\{z\ge x_i\}}+|x_i|\1_{\{z\ge -\sgn(x_i)\}}\big)\\
&=\sum_{i=1}^k\theta p_i(1+|x_i|)\,F_{Q_{x_i}}(z),
\end{align*}
that is, $U\oplus_\theta Q_1$ has the same distribution as the mixture of $Q_{x_1},\ldots,Q_{x_k}$ with weights $\theta p_i(1+|x_i|)$, $i=1,\ldots,k$. Thus, using the law invariance and the affinity of $u$, recall \eqref{eq:u.affine},  we get
\begin{equation}\label{eq:u.after.aff}
\textstyle u(U\oplus_\theta Q_1)=\sum_{i=1}^k\theta p_i(1+|x_i|)\,u(Q_{x_i}).
\end{equation}
Noting that $\theta u(U)=u(U\oplus_\theta Q_1)-(1-\theta)u(Q_1)$ due to \eqref{eq:u.affine}, dividing both sides of \eqref{eq:u.after.aff} by $\theta$, noting $(1-\theta)/\theta=\E|U|=\sum_{i=1}^kp_i|x_i|$, and using \eqref{eq:psi-def}, we get
\begin{equation}\label{eq:u-finite}
\textstyle u(U)=\sum_{i=1}^kp_i\big((1+|x_i|)\,u(Q_{x_i})-|x_i|\,u(Q_1)\big)=\sum_{i=1}^kp_i\,\psi(x_i)=\E\psi(U),
\end{equation}
which concludes the proof of equality $\bE\psi(U)=u(U)$ on $\bar\cX_0$.

Second, we  show that $\psi$ has at most polynomial growth on $\bR$. From \eqref{eq:u-finite} and \eqref{eq:psi-def}, it is sufficient to find $n\in\bN$ such that
\begin{equation}\label{eq:poly1}
|u(Q_x)|\le n(1+|x|)^n, \quad \textrm{for } x\in\bR.
\end{equation}
Assume \eqref{eq:poly1} does not hold, that is, there is a sequence $(y_n)_{n\in\bN}$, $y_n\in\bR$ such that $|u(Q_{y_n})|>n(1+|y_n|)^n$; note that for every $n\in\bN$ we have $y_n\neq0$, as $u(Q_0)=u(0)=0$. Setting $\alpha_n:=n^{-1}(1+|y_n|)^{-n}\in(0,1)$ and $W_n:=Q_{y_n}\oplus_{\alpha_n}0$, we get $|u(W_n)|=\alpha_n|u(Q_{y_n})|>1$, while
\begin{equation}\label{eq:contr.11}
\E|W_n|^p=\alpha_n\E|Q_{y_n}|^p\le\alpha_n(1+|y_n|)^p\le1/n,\quad \textrm{for $p\in [1,n]$}.
\end{equation}
This contradicts \eqref{eq:u-continuity},
as \eqref{eq:contr.11} implies $\mathbb{E}|W_n|^p\to 0$ for every $p\geq 1$, as $n\to\infty$, and consequently $u(W_n)\to u(0)=0$, while $|u(W_n)|>1$ for every $n\in\mathbb{N}$.

Finally, let us show that $\bE\psi(U)=u(U)$. Fix $U\in\cX_0$ and, for $n\in\bN$, set $V_n:=2^{-n}\lfloor2^nU\rfloor\,\1_{\{|U|\le n\}}$ and $U_n:=V_n-\E V_n$. Noting that $V_n\to U$ (a.s.), as $n\to\infty$, and $|V_n|\le|U|+1$, by the dominated convergence theorem we get $\E V_n\to0$. Consequently, $U_n\to U$ (a.s.), as $n\to\infty$, and $|U_n|\le|U|+2+\E|U|$, so that, using again the dominated convergence theorem, we get $\E|U_n-U|^p\to0$,  as $n\to\infty$, for every $p\ge1$. As $U_n$ takes finitely many values and $\psi$ is continuous with at most polynomial growth, using \eqref{eq:u-continuity}, \eqref{eq:u-finite}, and the dominated convergence theorem, we get
\begin{equation}\label{eq:space.111}
u(U)=\lim_{n\to\infty}u(U_n)=\lim_{n\to\infty}\E\psi(U_n)=\E\psi(U).
\end{equation} 
Recalling the translation invariance of $D$, for $U\in\cX$, we get $D(U)=D(U-\E U)=g\left(\E\psi(U-\E U)\right)$, which concludes the proof.
\end{proof}

\begin{lemma}[Moment separation for Gaussian intervals]\label{lm:interval-moments}
Let $Y\sim N(\mu_Y,\sigma_Y^2)$, for parameters $\mu_Y\in\bR$ and $\sigma_Y>0$,  and let $I_1,I_2\in S$. For $i\in\{1,2\}$, let $U_i$ have the conditional law of $Y-\E[Y\mid Y\in I_i]$ given $\{Y\in I_i\}$, and assume that $\E U_1^2=\E U_2^2$. Then
\begin{align}
\E U_1^3=\E U_2^3 &\iff I_1=I_2, \label{eq:third-separation}\\
\E U_1^4=\E U_2^4 &\iff I_2\in\{I_1,2\mu_Y-I_1\}. \label{eq:fourth-separation}
\end{align}
\end{lemma}
\begin{proof}
The left implications are immediate, that is, if $I_2=I_1$, then $U_2\overset{d}{=}U_1$, and if $I_2=2\mu_Y-I_1$, then $U_2\overset{d}{=}-U_1$. Let us now focus on the opposite implications. For any open interval $(\ell,r)\in S$, where $-\infty\leq\ell<r\leq\infty$, we write $m:=\E[Y\mid \ell<Y<r]$, $v:=\Var(Y\mid \ell<Y<r)$, $a:=m-\ell$, and $b:=r-m$. Let $U$ have the conditional law of $Y-m$ given $\{\ell<Y<r\}$, and let $\varphi_Y$ be the density of $Y$; note that the density $f$ of $U$ is given by
\begin{equation}\label{eq:f.density}
f(x)=\1_{[-a,b]}(x)\,\frac{\varphi_Y(x+m)}{\mathbb{P}[\ell<Y<r]},
\end{equation}
that is, $f$ is the density of $N(\mu_Y-m,\sigma_Y^2)$ restricted to $[-a,b]$ and renormalized; to ease the notation, we included endpoints $\{-a,b\}$ in the definition of $f$. We split the remainder of the proof into five steps, followed by a conclusion.

\smallskip
\noindent\textit{Step 1 (Dependence on the endpoints).} Assuming that $r$ and $\ell$ are finite, the conditional law of $Y-\ell$ given $\{\ell<Y<r\}$ is supported on $(0,r-\ell)$, has mean $a$ and variance $v$, and admits a log-concave density; hence it has an increasing failure rate, see \cite[Corollary 2]{BagBer2005}. Then, as the coefficient of variation of a non-exponential law with increasing failure rate is strictly smaller than one, see \cite[Theorem~4.8 and Corollary~4.9]{BarPro1965}, we get $v<a^2$. Similarly, applying the same argument to $r-Y$, we get $v<b^2$. Consequently, differentiating with respect to $\ell$ and $r$, by direct calculations, we get
\begin{equation}\label{eq:mv}
\begin{aligned}
\tfrac{d}{d\ell} m&=a f(-a)>0, &\qquad \tfrac{d}{d\ell} v&=-f(-a)\,(a^2-v)<0,\\
\tfrac{d}{dr} m&=b f(b)>0, & \tfrac{d}{dr} v&=f(b)\,(b^2-v)>0.
\end{aligned}
\end{equation}
Note that the bound $v<a^2$ (resp. $v<b^2$) requires only assumption $\ell>-\infty$ (resp. $r<\infty$), so that \eqref{eq:mv} holds for the finite endpoint even if the other endpoint is infinite. In particular, $v$ is strictly decreasing in $\ell$ and strictly increasing in $r$, so that $v<\sigma_Y^2$ unless $(\ell,r)=\bR$, and $v<\min\{\Var(Y\mid Y>\ell),\Var(Y\mid Y<r)\}$ for bounded $(\ell,r)$. Also, $\ell\mapsto\Var(Y\mid Y>\ell)$ is strictly decreasing with limits $\sigma_Y^2$ and $0$ at $-\infty$ and $\infty$, respectively, and, by symmetry, $r\mapsto\Var(Y\mid Y<r)$ is strictly increasing with limits $0$ and $\sigma_Y^2$; see \cite[Section 10.1]{JohKotBal1994} for the closed-form formulas of the truncated normal distribution.

\smallskip
\noindent\textit{Step 2 (Intervals with a fixed conditional variance).} Let $v_0:=\E U_1^2=\E U_2^2$. If $v_0=\sigma_Y^2$, then $I_1=I_2=\bR$ by Step~1, so we assume $v_0\in(0,\sigma_Y^2)$. By Step~1, there are unique $\ell_0,r_0\in\bR$ such that $\Var(Y\mid Y>\ell_0)=\Var(Y\mid Y<r_0)=v_0$. For $\ell<\ell_0$, the map $r\mapsto v$ is continuous and strictly increasing on $(\ell,\infty)$, with limits $0$ and $\Var(Y\mid Y>\ell)>v_0$, so that there is a unique $r(\ell)\in(\ell,\infty)$ for which $v=v_0$; for $\ell\geq\ell_0$, by Step~1, no bounded interval with left endpoint $\ell$ has conditional variance $v_0$. By \eqref{eq:mv} and the implicit function theorem, $r(\ell)$ is continuously differentiable with $\tfrac{d}{d\ell}r=-\tfrac{d}{d\ell}v/\tfrac{d}{dr}v>0$, and, by Step~1, $r(\ell)>r_0$. Thus, by monotonicity and continuity, $(\ell,r(\ell))$ converges to $(-\infty,r_0)$ as $\ell\to-\infty$, and to $(\ell_0,\infty)$ as $\ell\to\ell_0$. By the chain rule, \eqref{eq:mv}, and $\tfrac{d}{d\ell}r>0$, we get $\tfrac{d}{d\ell}m+\tfrac{d}{d\ell}r\tfrac{d}{dr}m>0$, so that $\ell\mapsto m(\ell,r(\ell))$ is strictly increasing. Consequently, the intervals in $S$ with conditional variance $v_0$ can be parametrized by $m\in[m_-,m_+]$, where $m_-:=\E[Y\mid Y<r_0]$ and $m_+:=\E[Y\mid Y>\ell_0]$ correspond to the two half-lines. From now on, with a slight abuse of notation, we write $(\ell(m),r(m))$ for the interval with conditional variance $v_0$ and conditional mean $m$. Note that $I\mapsto 2\mu_Y-I$ maps this family onto itself and $m$ to $2\mu_Y-m$, so that $m_-+m_+=2\mu_Y$.

\smallskip
\noindent\textit{Step 3 (Derivative identities).} For $m\in(m_-,m_+)$, the maps $a(m)=m-\ell(m)$ and $b(m)=r(m)-m$ are continuously differentiable; we write $f_m$ for the density \eqref{eq:f.density} of $U$. By \eqref{eq:f.density}, $\log f_m(x)$ is equal to $-(x+m-\mu_Y)^2/(2\sigma_Y^2)$ plus a term that does not depend on $x$, so that $\tfrac{d}{dm}\log f_m(x)=(k(m)-x)/\sigma_Y^2$ on $(-a(m),b(m))$, for some $k(m)\in\bR$. Fix $m_0\in(m_-,m_+)$ and let $h:\bR\to\bR$ be a polynomial whose coefficients may depend on $m_0$, but not on $m$, and such that $h(-a(m_0))=h(b(m_0))=0$. By the Leibniz integral rule, the boundary terms vanish at $m=m_0$ as $h(-a(m_0))=h(b(m_0))=0$, so that, using $\tfrac{d}{dm}f_m(x)=f_m(x)\,\tfrac{d}{dm}\log f_m(x)$, we get
\begin{equation}\label{eq:dp}
\tfrac{d}{dm}\E h(U)\big|_{m=m_0}=\int_{-a(m_0)}^{b(m_0)}h(x)\,f_{m_0}(x)\,\tfrac{k(m_0)-x}{\sigma_Y^2}\,dx=\tfrac{\E[h(U)(k(m_0)-U)]}{\sigma_Y^2},
\end{equation}
where $U$ on the right-hand side has density $f_{m_0}$.
Now, let $h_1(x):=(x+a(m_0))(b(m_0)-x)$, $h_2(x):=-h_1(x)(x-k(m_0))$, and $h_3(x):=(x^2-a(m_0)^2)(x^2-b(m_0)^2)$. As $\E U=0$ and $\E U^2=v_0$ do not depend on $m$, the derivatives of $\E h_1(U)$, $\E h_2(U)$, and $\E h_3(U)$ are equal to $0$, $\tfrac{d}{dm}\E U^3$, and $\tfrac{d}{dm}\E U^4$, respectively, at $m=m_0$. As $m_0$ is arbitrary, from now on we drop it from the notation, that is, we write $m$, $a$, $b$, $k$, and $f$ for $m_0$, $a(m_0)$, $b(m_0)$, $k(m_0)$, and $f_{m_0}$, respectively. Applying \eqref{eq:dp} to $h_1$, $h_2$, and $h_3$, we get
\begin{equation}\label{eq:three-identities}
\E[h_1(U)U]=k\,\E h_1(U),\quad \tfrac{d}{dm}\E U^3=\tfrac{\E[h_1(U)(U-k)^2]}{\sigma_Y^2},\quad \tfrac{d}{dm}\E U^4=\tfrac{k\,\E h_3(U)-\E[Uh_3(U)]}{\sigma_Y^2}.
\end{equation}

\smallskip
\noindent\textit{Step 4 (Third moment monotonicity).} As $h_1>0$ on $(-a,b)$, by \eqref{eq:three-identities}, we get $\tfrac{d}{dm}\E U^3>0$ for $m\in(m_-,m_+)$. Hence, by continuity, $m\mapsto\E U^3$ is strictly increasing on $[m_-,m_+]$.

\smallskip
\noindent\textit{Step 5 (Fourth moment monotonicity).} Let us now assume that $m\in(\mu_Y,m_+)$; then
\[
f(-x)=e^{2(m-\mu_Y)x/\sigma_Y^2}f(x)>f(x)
\]
for $0<x<\min(a,b)$, so $\E U=0$ implies $a<b$. Setting $\delta:=(b-a)/2>0$, $V:=|U-\delta|$, and $\rho(x):=f(\delta+x)/f(\delta-x)=e^{-2(m-\mu_Y+\delta)x/\sigma_Y^2}$ for $0<x<(a+b)/2$, and noting that, given $V$, the variable $U$ takes the values $\delta\pm V$ with probabilities proportional to $f(\delta\pm V)$, we get
\[
h_1(U)=\big((a+b)/2\big)^2-V^2\quad \textrm{and}\quad \E[U\mid V]=\delta-V\,\frac{1-\rho(V)}{1+\rho(V)},
\]
which are both strictly decreasing in $V$. Consequently, as $h_1(U)$ is a function of $V$, using Chebyshev's association inequality, see e.g.\ \cite[Theorem 2.14]{BouLugMas2013}, we get
\[
\E[h_1(U)U]=\E\left[h_1(U)\,\E[U\mid V]\right]>\E h_1(U)\,\E U=0,
\]
so that, by \eqref{eq:three-identities} and $\E h_1(U)>0$, we get $k>0$. Furthermore, we have $\E h_3(U)=\Var(U^2)+(a^2-v_0)(b^2-v_0)>0$, and, as $h_3>0$ on $(-a,a)$ and $h_3<0$ on $(a,b)$, we get
\[
\E[U\,h_3(U)]=\int_0^a x\,h_3(x)\big(f(x)-f(-x)\big)\,dx+\int_a^b x\,h_3(x)f(x)\,dx<0.
\]
Thus, by \eqref{eq:three-identities}, we obtain $\tfrac{d}{dm}\E U^4>0$ for $m\in(\mu_Y,m_+)$. As $I\mapsto 2\mu_Y-I$ maps $m$ to $2\mu_Y-m$ and $U$ to $-U$ in law, the values of $\E U^4$ at $m$ and at $2\mu_Y-m$ coincide. Hence, by continuity, $m\mapsto\E U^4$ is strictly increasing in $|m-\mu_Y|$ on $[m_-,m_+]$.

\smallskip
\noindent Let us now conclude the proof. By Step~2, we have $I_i=(\ell(m_i),r(m_i))$ for some $m_i\in[m_-,m_+]$, $i\in\{1,2\}$. By Step~4, $\E U_1^3=\E U_2^3$ implies $m_1=m_2$, that is, $I_1=I_2$. By Step~5, $\E U_1^4=\E U_2^4$ implies $|m_1-\mu_Y|=|m_2-\mu_Y|$, that is, $m_2\in\{m_1,2\mu_Y-m_1\}$, so that $I_2\in\{I_1,2\mu_Y-I_1\}$. This proves \eqref{eq:third-separation}--\eqref{eq:fourth-separation}.
\end{proof}

\section*{Statements and Declarations}

\subsection*{Acknowledgements}
Aleksandra Bieniek and Marcin Pitera acknowledge support from the National Science Centre, Poland, via project 2024/53/B/HS4/00433. Damian Jelito acknowledges support from the National Science Centre, Poland, via project 2024/53/B/ST1/00703. The authors also acknowledge complimentary access to ChatGPT through OpenAI's ChatGPT for Academic Researchers program.

\subsection*{Declaration of AI use}
During the preparation of this article, the authors used ChatGPT (OpenAI) and Claude (Anthropic) to assist with exploring and checking mathematical arguments, searching the literature, and preparing and revising the manuscript. The authors assume full responsibility for the content of this article, including all mathematical results, arguments, and references.

\subsection*{Data availability} No datasets were generated or analyzed in this study.

\subsection*{Competing interests} Apart from the support acknowledged above, the authors have no relevant financial or non-financial interests to disclose.

\end{document}